\documentclass[11pt,reqno]{amsart}

\usepackage[T1]{fontenc}
\usepackage[utf8]{inputenc}
\usepackage{amsmath,amssymb,amsthm,mathtools}
\usepackage{booktabs}
\usepackage{multirow}
\usepackage[margin=1.05in]{geometry}
\usepackage[colorlinks=true,linkcolor=black,citecolor=black,urlcolor=blue]{hyperref}
\usepackage[protrusion=true,expansion=false]{microtype}
\usepackage{graphicx}
\usepackage[section]{placeins}

\theoremstyle{plain}
\newtheorem{theorem}{Theorem}[section]
\newtheorem{lemma}[theorem]{Lemma}

\newtheorem{corollary}[theorem]{Corollary}
\theoremstyle{definition}
\newtheorem{definition}[theorem]{Definition}
\newtheorem{example}[theorem]{Example}
\theoremstyle{remark}
\newtheorem{remark}[theorem]{Remark}

\numberwithin{equation}{section}

\newcommand{\RR}{\mathbb{R}}
\newcommand{\ZZ}{\mathbb{Z}}

\newcommand{\J}{J}
\newcommand{\Tw}{T_w^{\tau}}
\newcommand{\TwK}{T_w^{\tau,K}}
\newcommand{\Dt}{D_{\tan}}
\DeclareMathOperator{\supp}{supp}

\begin{document}

\title[Trigonometric Kantorovich sampling operators]
{Approximation by trigonometric sampling Kantorovich operators}

\author[T. Acar]{Tuncer Acar$^{1,2}$}
\author[M. E. Bayrakc{\i}]{Muhammed Emre Bayrakc{\i}$^{1,2}$}

\thanks{$^{1}$Department of Mathematics, Faculty of Science, Sel\c{c}uk University,
42003, Konya, T\"urkiye}
\thanks{$^{2}$Constructive Mathematical Analysis Research Laboratory (CMARL),
Sel\c{c}uk University, 42003, Konya, T\"urkiye}
\thanks{E-mail: \texttt{tunceracar@ymail.com} (T.~Acar),
\texttt{emre\_bayrakci@yahoo.com} (M.~E.~Bayrakc{\i})}

\date{\today}


\begin{abstract}
We introduce and study the trigonometric sampling Kantorovich operators $\TwK$ on
the finite interval $\J=(-\pi/2,\pi/2)$, in which the samples of the trigonometric
sampling series of \cite{ADT2026} are replaced by mean values taken with
respect to the measure $d\mu=\sec^{2}x\,dx$, the nodes being allowed to be
irregularly spaced. We first prove that the operators are
well defined on bounded measurable functions and obtain pointwise and uniform
convergence. We then give a quantitative estimate for the rate of convergence in
terms of the modulus of continuity attached to the group law
$x\oplus s=\arctan(\tan x+s)$, with an explicit constant depending only on two
discrete moments of the kernel. Passing to integral norms, we show that the
operators are bounded on $L^{p}_{\mu}(\J)$, $1\le p<\infty$, with an explicit norm
estimate, and deduce by density that $\TwK f\to f$ in $L^{p}_{\mu}(\J)$ for every
$f\in L^{p}_{\mu}(\J)$.
\end{abstract}

\maketitle

\section{Introduction}\label{sec:intro}

The Whittaker--Kotel'nikov--Shannon theorem reconstructs a band-limited signal of
finite energy from its samples \cite{Whit1915,Shannon1949}. Since signals met in
practice are rarely band-limited, Butzer and his school developed an approximate
sampling theory for not necessarily band-limited functions; see the surveys
\cite{BSS1988,BS1992}. Its basic tool is the generalized sampling series
\cite{BRS1987}
\begin{equation}\label{eq:gen}
G_w^{\chi}F(y)=\sum_{k\in\ZZ}F\Big(\frac kw\Big)\chi(wy-k),\qquad y\in\RR,\ w>0,
\end{equation}
where $\chi$ is a kernel satisfying suitable approximation conditions. Since
\eqref{eq:gen} is built from point evaluations, it is defined on spaces of continuous
functions only; the \emph{sampling Kantorovich operators}, in which $F(k/w)$ is
replaced by the mean value of $F$ over $[k/w,(k+1)/w]$, were introduced in
\cite{BVBS2007} to deal with merely integrable functions.

Sampling Kantorovich operators have since been studied in many directions. The
order of approximation was investigated in \cite{CV2014}, and multivariate versions,
with applications to image processing, in \cite{CV2011}. Quantitative estimates in
Orlicz spaces were given in \cite{CV2019a,ACCSV2021}, and the behaviour at jump
discontinuities was analysed in \cite{CMV2017}. By the inverse results of
\cite{CV2019b,CV2019c}, for suitable kernels the order $w^{-1}$ cannot be improved
unless the function is constant. Characterizations of the rate are known for
generalized sampling operators \cite{AD2022} and, in variable exponent Lebesgue
spaces, for sampling Kantorovich operators \cite{Draganov2024}. Sampling-type
operators were also studied in weighted spaces \cite{AACTV2022,AAACTV2022}, with
Durrmeyer-type and more general Kantorovich-type averages \cite{CPV2023,OT2016},
and similar averages appear in neural network operators of Steklov type
\cite{KTA}.

Similar theories have been developed for functions on other domains. For
instance, exponential sampling series and their Kantorovich forms, which rely on
Mellin analysis, act on functions defined on $(0,\infty)$ \cite{AAK2022,AK2023}. Acar et al.~\cite{ADT2026} formalized a \emph{transference
principle}: for a bijection $\varphi\colon \J\to\RR$ of an interval $\J$,
\[
G_w^{\chi,\varphi}f(x)=G_w^{\chi}\big(f\circ\varphi^{-1}\big)(\varphi(x))
=\sum_{k\in\ZZ}f\Big(\varphi^{-1}\Big(\frac kw\Big)\Big)\chi(w\varphi(x)-k),
\]
and, taking $\varphi=\tan$ on $\J=(-\pi/2,\pi/2)$, introduced the
\emph{trigonometric sampling series}
\begin{equation}\label{eq:trig}
\Tw f(x)=\sum_{k\in\ZZ}\tau\big(\arctan(w\tan x-k)\big)\,f\Big(\arctan\frac kw\Big).
\end{equation}
Its nodes $\arctan(k/w)$ cluster at the two endpoints, which makes \eqref{eq:trig}
suitable for signals that oscillate or become singular as $x\to\pm\pi/2$.

Since \eqref{eq:trig} relies on point evaluations, it is not defined on spaces of integrable functions. The set of nodes is a null set; hence, two functions that agree almost everywhere may have different images under $\Tw$. Therefore, we define the \emph{trigonometric Kantorovich
sampling operator}
\begin{equation}\label{eq:TK}
\TwK f(x)=\sum_{k\in\ZZ}\tau\big(\arctan(w\tan x-t_k)\big)\,
\Big\{\frac{w}{\Delta_k}\int_{x_k^{w}}^{x_{k+1}^{w}}f(u)\sec^{2}u\,du\Big\},
\qquad x_k^{w}=\arctan\frac{t_k}{w},
\end{equation}
Here, each sample is replaced by the mean value of $f$ over the corresponding cell with respect to the measure $d\mu=\sec^{2}x\,dx$. We also allow the nodes to be irregularly spaced. The weight $\sec^{2}u$ is not a choice. It is the only one for which the transference identity survives the Kantorovich modification (Section~\ref{sec:prelim}). 
Since $\mu(\J)=\infty$, the interval is bounded but the measure is not finite. This property captures the behaviour of $f$ at the endpoints.

For this operator, we establish well-definedness on bounded measurable functions and prove its pointwise and uniform convergence. We also provide a quantitative estimate for $\Vert{}T_w^{\tau,K} f - f\Vert{}_J$ in terms of a modulus of continuity with an explicit constant, and show boundedness and convergence on $L_\mu^p(J)$ for every $f \in L_\mu^p(J)$.
\begin{itemize}
\item[(a)] On $\J$ there is no translation, so the modulus of continuity must be
built from the group law
\begin{equation}\label{eq:group}
x\oplus s:=\arctan(\tan x+s),\qquad x\in \J,\ s\in\RR,
\end{equation}
under which $(\J,\oplus)\cong(\RR,+)$. The resulting modulus
$\omega^{\oplus}(f,\cdot)$ is equivalent to a weighted $K$-functional with the
differential operator $\Dt g=\cos^{2}x\,g'(x)$ (for the classical equivalence on
$\RR$ see \cite{DL1993}). Thus the smoothness required of $f$ is
automatically relaxed near the endpoints.
\item[(b)] Since $\mu(\J)=\infty$, the elementary implication
``$\|\cdot\|_{\infty}\to0$ $\Rightarrow$ $\|\cdot\|_{p}\to0$'', available whenever
the underlying measure is finite, is \emph{false} here, and the passage from uniform
to integral norms must be organized differently (Lemma~\ref{lem:cc}).
\end{itemize}

Our quantitative estimate (Theorem~\ref{thm:rate}) reads
\[
\big\|\TwK f-f\big\|_{\J}\le\Big[(1+\Delta)\,M_{0,\Pi}(\tau)+M_{1,\Pi}(\tau)\Big]\,
\omega^{\oplus}\Big(f,\frac1w\Big),
\]
and the norm estimate (Theorem~\ref{thm:bdd}) reads
\[
\big\|\TwK f\big\|_{p,\mu}\le
M_{0,\Pi}(\tau)^{1-1/p}\,\|\tau\|_{1,\mu}^{1/p}\,\delta^{-1/p}\,
\|f\|_{p,\mu}.
\]
For a nonnegative kernel and equally spaced nodes, this shows that $T_w^{\tau, K}$ is a contraction on $L_\mu^p(J)$ for every $p$.

We also prove a quantitative Voronovskaja-type theorem
(Theorem~\ref{thm:voron}). Results of this kind are well known for positive linear
operators \cite{AAR2016,AAG2017} and for sampling-type series
\cite{BM2009,AAACTV2022,AK2023}. As a consequence, for smooth $f$ the order $w^{-1}$
cannot be improved unless $f$ is constant (Corollary~\ref{cor:voron}), in agreement
with the saturation results of \cite{CV2019b,CV2019c} on $\RR$.

\section{Preliminaries}\label{sec:prelim}

Throughout, $\J:=(-\pi/2,\pi/2)$ and
\[
d\mu(x):=\sec^{2}x\,dx,\qquad \mu(E)=|\tan(E)|,\qquad \mu(\J)=\infty .
\]
We write $M(\J)$ for the $\mu$-measurable functions on $\J$ and
$\Phi f:=f\circ\arctan$ for the transference map, a linear bijection of $M(\J)$ onto
$M(\RR)$. The substitution $y=\tan x$ gives
\begin{equation}\label{eq:isom}
\int_{\J}\Psi(|f|)\,d\mu=\int_{\RR}\Psi(|\Phi f|)\,dy
\end{equation}
for every nonnegative Borel $\Psi$, hence
\begin{equation}\label{eq:isom2}
\|f\|_{p,\mu}:=\Big(\int_{\J}|f|^{p}d\mu\Big)^{1/p}=\|\Phi f\|_{L^{p}(\RR)},\qquad
\|f\|_{\J}:=\sup_{\J}|f|=\|\Phi f\|_{\RR}.
\end{equation}
We denote by $L^{p}_{\mu}(\J)$, $1\le p<\infty$, the corresponding Lebesgue space.

The operation \eqref{eq:group} satisfies $\tan(x\oplus s)=\tan x+s$, so
$(\J,\oplus)$ is a group isomorphic to $(\RR,+)$ via $\tan$, and
\begin{equation}\label{eq:transl}
\Phi\big(f(\cdot\oplus s)\big)(y)=(\Phi f)(y+s),\qquad y\in\RR .
\end{equation}
The \emph{modulus of continuity of $f$ on $(\J,\oplus)$} is
\begin{equation}\label{eq:omega}
\omega^{\oplus}(f,\eta):=\sup_{0<|s|\le\eta}\sup_{x\in \J}\big|f(x\oplus s)-f(x)\big|
\qquad(\eta>0),
\end{equation}
so that, by \eqref{eq:transl}, $\omega^{\oplus}(f,\eta)=\omega(\Phi f,\eta)$, the
ordinary modulus of continuity on $\RR$. In particular, for every $\lambda>0$,
\begin{equation}\label{eq:omegaprop}
\omega^{\oplus}(f,\lambda\eta)\le(1+\lambda)\,\omega^{\oplus}(f,\eta).
\end{equation}
We set
\[
\mathcal{C}(\J):=\{f\in M(\J):\ \Phi f\in C(\RR)\},\qquad
C_c(\J):=\{f\in C(\J):\ \supp f\subset \J\},
\]
$C(\RR)$ denoting the uniformly continuous and bounded functions on $\RR$; thus a
bounded function $f\in M(\J)$ belongs to $\mathcal{C}(\J)$ if and only if
$\omega^{\oplus}(f,\eta)\to0$ as $\eta\to0^{+}$ and $\Phi(C_c(\J))=C_c(\RR)$. Finally, writing
$\Dt g(x):=\cos^{2}x\,g'(x)$, one has $\Phi(\Dt g)=(\Phi g)'$ and the equivalence
\begin{equation}\label{eq:Kfunc}
\omega^{\oplus}(f,\eta)\ \sim\ K_{\tan}(f,\eta):=\inf_{g}
\big\{\|f-g\|_{\J}+\eta\,\|\Dt g\|_{\J}\big\},
\end{equation}
see \cite[Prop.~5]{ADT2026}. We say that $f\in\mathrm{Lip}^{\oplus}_{M}(\alpha)$,
$0<\alpha\le1$, if $\omega^{\oplus}(f,\eta)\le M\eta^{\alpha}$ for all $\eta>0$.

Let $\Pi=\{t_k\}_{k\in\ZZ}\subset\RR$ satisfy
\begin{equation}\label{eq:nodes}
t_k<t_{k+1},\qquad \lim_{k\to\pm\infty}t_k=\pm\infty,\qquad
0<\delta\le\Delta_k:=t_{k+1}-t_k\le\Delta<\infty,
\end{equation}
and for $w>0$ set
\begin{equation}\label{eq:cells}
x_k^{w}:=\arctan\Big(\frac{t_k}{w}\Big),\qquad I_k^{w}:=[x_k^{w},x_{k+1}^{w}],
\qquad \mu(I_k^{w})=\frac{\Delta_k}{w}.
\end{equation}
A function $\tau\colon \J\to\RR$ is a \emph{trigonometric kernel} if, with
\begin{equation}\label{eq:chi}
\chi(y):=\tau(\arctan y),\qquad y\in\RR,
\end{equation}
one has:
\begin{itemize}
	\item[(K1)] $\chi\in L^{1}(\RR)$, i.e.\ $\tau\in L^{1}_{\mu}(\J)$, and $\tau$ is bounded in a neighbourhood of the origin;
	\item[(K2)] $\sum_{k\in\ZZ}\chi(u-t_k)=1$ for every $u\in\RR$;
	\item[(K3)] $M_{\beta,\Pi}(\tau):=\sup_{u}\sum_{k}|\chi(u-t_k)||u-t_k|^{\beta}<\infty$ for some $\beta>0$.
\end{itemize} We abbreviate
\begin{equation}\label{eq:moments}
\|\tau\|_{1,\mu}:=\int_{\J}|\tau|\,d\mu=\|\chi\|_{L^{1}(\RR)}.
\end{equation}
The following elementary properties of the kernel sums will be used repeatedly.

\begin{lemma}\label{lem:kernel}
Let $\tau$ be a trigonometric kernel. Then
\begin{enumerate}
\item[(i)] $M_{0,\Pi}(\tau)<+\infty$;
\item[(ii)] for every $\gamma>0$,
\begin{equation}\label{eq:tail}
\lim_{w\to\infty}\ \sup_{u\in\RR}\sum_{|u-t_k|>\gamma w}|\chi(u-t_k)|=0 ;
\end{equation}
\item[(iii)] for all $\gamma,\varepsilon>0$ and every $M>\gamma$ one has
\begin{equation}\label{eq:tail2}
\int_{|y|>M}w\,|\chi(wy-t_k)|\,dy<\varepsilon
\end{equation}
for all sufficiently large $w$ and all $k$ with $t_k/w\in[-\gamma,\gamma]$.
\end{enumerate}
\end{lemma}

\begin{proof}
(i) By (K1) there are $T>0$ and $0<a<\delta$ with $|\chi(v)|\le T$ for
$|v|\le a$. Splitting the sum at $|u-t_k|=a$ and using that the $t_k$ are
$\delta$-separated, the first part contains at most two terms (an interval of
length $2a<2\delta$ contains at most two of the $t_k$) and is bounded by
$2T$, while for the second part
$|\chi(u-t_k)|\le a^{-\beta}|u-t_k|^{\beta}|\chi(u-t_k)|$, so that it is bounded by
$a^{-\beta}M_{\beta,\Pi}(\tau)$, which is finite by (K3).

(ii) For $|u-t_k|>\gamma w$ one has
$|\chi(u-t_k)|\le(\gamma w)^{-\beta}|u-t_k|^{\beta}|\chi(u-t_k)|$, whence the sum in
\eqref{eq:tail} is at most $(\gamma w)^{-\beta}M_{\beta,\Pi}(\tau)\to0$.

(iii) Since $\chi\in L^{1}(\RR)$ there is $M_0>0$ with
$\int_{|v|>M_0}|\chi(v)|\,dv<\varepsilon$. Let $M>\gamma$. The substitution $v=wy-t_k$ gives, for $t_k/w\in[-\gamma,\gamma]$,
\[
\int_{|y|>M}w\,|\chi(wy-t_k)|\,dy=\int_{|v+t_k|>wM}|\chi(v)|\,dv
\le\int_{|v|>w(M-\gamma)}|\chi(v)|\,dv<\varepsilon
\]
as soon as $w(M-\gamma)>M_0$, which holds for all large $w$.
\end{proof}

\begin{definition}\label{def:op}
Let $\tau$ be a trigonometric kernel and $\Pi$ as in \eqref{eq:nodes}. For $w>0$ and
$f\colon \J\to\RR$ locally $\mu$-integrable, the \emph{trigonometric Kantorovich
sampling operator} is defined by \eqref{eq:TK}, that is,
\begin{equation}\label{eq:TK2}
\big(\TwK f\big)(x)=\sum_{k\in\ZZ}\tau\big(\arctan(w\tan x-t_k)\big)\,a_k^{w}(f),
\qquad
a_k^{w}(f):=\frac{1}{\mu(I_k^{w})}\int_{I_k^{w}}f\,d\mu .
\end{equation}
\end{definition}

The coefficient $a_k^{w}(f)$ is the mean value of $f$ over the cell $I_k^{w}$ with
respect to $\mu$; in the transferred variable it is the ordinary mean of
$F=\Phi f$ over $[t_k/w,t_{k+1}/w]$. Consequently one has the transference identity
\begin{equation}\label{eq:transfid}
\big(\TwK f\big)(x)=\big(S_w^{\chi}F\big)(\tan x),\qquad
S_w^{\chi}F(y)=\sum_{k}\chi(wy-t_k)\Big\{\frac{w}{\Delta_k}
\int_{t_k/w}^{t_{k+1}/w}F\Big\},
\end{equation}
$S_w^{\chi}$ being the Kantorovich sampling operator of \cite{BVBS2007}; together
with \eqref{eq:isom2} this converts every statement on $\J$ into one on $\RR$ and
back. We shall use \eqref{eq:transfid} freely.

\section{Main results in spaces of continuous functions}\label{sec:cont}

We begin with the well-definedness of the operators.

\begin{theorem}\label{thm:welldef}
Let $\tau$ be a trigonometric kernel and let $f\colon \J\to\RR$ be bounded and
measurable. Then for every $w>0$ the series \eqref{eq:TK2} converges absolutely at
every point of $\J$, uniformly on compact subsets of $\J$, and
\begin{equation}\label{eq:welldef}
\big\|\TwK f\big\|_{\J}\ \le\ M_{0,\Pi}(\tau)\,\|f\|_{\J}\ <\ +\infty .
\end{equation}
\end{theorem}

\begin{proof}
For every $k$ and every $w>0$, \eqref{eq:cells} gives
\[
\big|a_k^{w}(f)\big|\le\frac{1}{\mu(I_k^{w})}\int_{I_k^{w}}|f|\,d\mu\le\|f\|_{\J},
\]
so the series in \eqref{eq:TK2} is dominated termwise by
$\|f\|_{\J}\,|\chi(w\tan x-t_k)|$, whose sum is at most $M_{0,\Pi}(\tau)\|f\|_{\J}$
by Lemma~\ref{lem:kernel}(i). This gives absolute convergence at every $x\in \J$ and
the bound \eqref{eq:welldef}. For the local uniformity let $K\subset \J$ be compact
and $R:=\sup_{K}|w\tan x|<\infty$. If $|t_k|>N+R$ and $x\in K$, then
$|w\tan x-t_k|>N$, so that, by (K3),
\[
\sup_{x\in K}\ \sum_{|t_k|>N+R}\big|\chi(w\tan x-t_k)\big|
\le\sup_{u\in\RR}\sum_{|u-t_k|>N}|\chi(u-t_k)|\le N^{-\beta}M_{\beta,\Pi}(\tau)
\xrightarrow[N\to\infty]{}0 ,
\]
i.e.\ the tails of the series are uniformly small on $K$. If $f\equiv c$ then
$a_k^{w}(c)=c$ for all $k$ and $\TwK c=c\sum_k\chi(w\tan x-t_k)=c$ by (K2).
\end{proof}

\begin{remark}\label{rem:notunif}
The convergence in Theorem~\ref{thm:welldef} is in general \emph{not} uniform on
the whole of $\J$, and the uniform bound \eqref{eq:welldef} cannot give it: the
Weierstrass test would require $\sum_k\sup_{x\in \J}|\chi(w\tan x-t_k)|<\infty$,
whereas each supremum equals $\|\chi\|_{\infty}$ because $w\tan x$ ranges over all
of $\RR$.
\end{remark}

\begin{theorem}\label{thm:conv}
Let $f\colon \J\to\RR$ be bounded and measurable. Then
\[
\lim_{w\to\infty}\big(\TwK f\big)(x)=f(x)
\]
at every point $x\in \J$ at which $f$ is continuous. If $f\in\mathcal{C}(\J)$, then
\[
\lim_{w\to\infty}\big\|\TwK f-f\big\|_{\J}=0 .
\]
\end{theorem}

\begin{proof}
Let $x$ be a point of continuity of $f$ and let $\varepsilon>0$. Choose $\gamma>0$
with $|f(z)-f(x)|<\varepsilon$ whenever $|\tan z-\tan x|<\gamma$, and let $\bar w$ be
such that $\Delta/w<\gamma/2$ for $w\ge\bar w$. Since $\TwK$ reproduces constants,
\[
\TwK f(x)-f(x)=\sum_{k\in\ZZ}\chi(w\tan x-t_k)\,
\frac{1}{\mu(I_k^{w})}\int_{I_k^{w}}\big[f(u)-f(x)\big]d\mu(u)=:J_1+J_2 ,
\]
where $J_1$ gathers the indices with $|w\tan x-t_k|\le\gamma w/2$ and $J_2$ the rest.
If $|w\tan x-t_k|\le\gamma w/2$ and $u\in I_k^{w}$, then $\tan u$ lies between
$t_k/w$ and $t_{k+1}/w$, so
\[
|\tan u-\tan x|\le\Big|\tan u-\frac{t_k}{w}\Big|+\Big|\frac{t_k}{w}-\tan x\Big|
\le\frac{\Delta}{w}+\frac{\gamma}{2}<\gamma ,
\]
whence $|J_1|\le\varepsilon\,M_{0,\Pi}(\tau)$. For $J_2$ we use
$|f(u)-f(x)|\le2\|f\|_{\J}$, so that
\[
|J_2|\le2\|f\|_{\J}\!\!\sum_{|w\tan x-t_k|>\gamma w/2}\!\!|\chi(w\tan x-t_k)| ,
\]
which tends to $0$ as $w\to\infty$, uniformly in $x$, by \eqref{eq:tail}. As
$\varepsilon>0$ was arbitrary, the first assertion follows. If
$f\in\mathcal{C}(\J)$ the same $\gamma$ works for all $x$ simultaneously, so both
estimates are uniform in $x$ and the second assertion follows as well.
\end{proof}

\begin{theorem}\label{thm:rate}
Let $\tau$ be a trigonometric kernel with $M_{1,\Pi}(\tau)<\infty$ and let
$f\in\mathcal{C}(\J)$. Then for every $w>0$
\begin{equation}\label{eq:rate}
\big\|\TwK f-f\big\|_{\J}\ \le\ c(\tau)\,\omega^{\oplus}\Big(f,\frac1w\Big),
\qquad
c(\tau):=(1+\Delta)\,M_{0,\Pi}(\tau)+M_{1,\Pi}(\tau).
\end{equation}
For the uniform partition $t_k=k$ one has $\Delta=1$ and
$c(\tau)=2M_{0,\Pi}(\tau)+M_{1,\Pi}(\tau)$.
\end{theorem}

\begin{proof}
Put $F=\Phi f$ and $y=\tan x$. Using the reproduction of constants and
\eqref{eq:transfid},
\[
\big|\TwK f(x)-f(x)\big|
\le\sum_{k\in\ZZ}|\chi(wy-t_k)|\;\frac{w}{\Delta_k}
\int_{t_k/w}^{t_{k+1}/w}\big|F(u)-F(y)\big|\,du .
\]
For $u\in[t_k/w,t_{k+1}/w]$,
\[
|u-y|\le\Big|u-\frac{t_k}{w}\Big|+\Big|\frac{t_k}{w}-y\Big|
\le\frac{\Delta_k}{w}+\frac{|t_k-wy|}{w}
=\frac{1}{w}\Big(\Delta_k+|wy-t_k|\Big),
\]
so that, by \eqref{eq:omegaprop} applied with $\eta=1/w$ and
$\lambda=\Delta_k+|wy-t_k|$,
\[
\big|F(u)-F(y)\big|\le\omega\big(F,|u-y|\big)
\le\Big(1+\Delta+|wy-t_k|\Big)\,\omega\Big(F,\frac1w\Big).
\]
The inner integral is an average, so inserting this bound and summing,
\[
\big|\TwK f(x)-f(x)\big|\le\omega\Big(F,\frac1w\Big)\sum_{k\in\ZZ}
\Big(1+\Delta+|wy-t_k|\Big)|\chi(wy-t_k)|,
\]
and the last sum is at most
$(1+\Delta)M_{0,\Pi}(\tau)+M_{1,\Pi}(\tau)$. Since
$\omega(F,\cdot)=\omega^{\oplus}(f,\cdot)$ and
$\|\cdot\|_{\J}=\|\Phi(\cdot)\|_{\RR}$, this is \eqref{eq:rate}.
\end{proof}

\begin{corollary}\label{cor:lip}
Under the hypotheses of Theorem~\ref{thm:rate}:
\begin{enumerate}
\item[(i)] if $f\in\mathrm{Lip}^{\oplus}_{M}(\alpha)$, $0<\alpha\le1$, then
$\|\TwK f-f\|_{\J}\le c(\tau)\,M\,w^{-\alpha}$;
\item[(ii)] if $f$ is differentiable on $\J$ with $\Dt f=\cos^{2}\!x\,f'\in L^{\infty}(\J)$,
then
\[
\big\|\TwK f-f\big\|_{\J}\le\frac{c(\tau)}{w}\,\big\|\cos^{2}\!x\,f'\big\|_{\J};
\]
\item[(iii)] in general, $\|\TwK f-f\|_{\J}\le 2\,c(\tau)\,K_{\tan}(f,1/w)$ with
$K_{\tan}$ as in \eqref{eq:Kfunc}.
\end{enumerate}
\end{corollary}

\begin{proof}
(i) is immediate. For (ii) note that
$\omega^{\oplus}(f,\eta)=\omega(\Phi f,\eta)\le\eta\|(\Phi f)'\|_{\RR}
=\eta\|\Dt f\|_{\J}$. For (iii), let $g$ be admissible in \eqref{eq:Kfunc}; then
$|f(x\oplus s)-f(x)|\le2\|f-g\|_{\J}+|g(x\oplus s)-g(x)|\le2\|f-g\|_{\J}+|s|\,
\|\Dt g\|_{\J}$, so $\omega^{\oplus}(f,\eta)\le2\|f-g\|_{\J}+\eta\|\Dt g\|_{\J}$.
Taking the infimum over $g$ gives $\omega^{\oplus}(f,\eta)\le2K_{\tan}(f,\eta)$, and
(iii) follows from Theorem~\ref{thm:rate}.
\end{proof}

\begin{remark}\label{rem:weight}
Part (ii) displays the effect of the geometry: the quantity that must be bounded is
not $f'$ but $\cos^{2}\!x\,f'$, so $f$ may have an unbounded derivative at the
endpoints (indeed $|f'(x)|$ may grow like $(\pi/2-|x|)^{-2}$) without affecting the
rate. This is the analytic expression of the clustering of the nodes $x_k^{w}$ at
$\pm\pi/2$.
\end{remark}

\subsection{A quantitative Voronovskaja theorem}\label{subsec:voron}

\begin{theorem}\label{thm:voron}
	Let $t_k=k$, and let $\tau$ be a trigonometric kernel with
	$M_{2,\Pi}(\tau):=\sup_{u\in\RR}\sum_{k\in\ZZ}|\chi(u-k)|\,|u-k|^{2}<\infty$ and
	constant first moment $m_1 (m_1\neq -1/2)$, that is, $\sum_{k\in\ZZ}\chi(u-k)(k-u)=m_1$ for every
	$u\in\RR$. Let $f$ be differentiable on $\J$ with $\Dt f\in\mathcal C(\J)$. Then
	for every $w>0$
	\begin{equation}\label{eq:voron}
		\Big\|\,w\big(\TwK f-f\big)-\Big(m_1+\frac12\Big)\Dt f\,\Big\|_{\J}
		\le c_V(\tau)\,\omega^{\oplus}\Big(\Dt f,\frac1w\Big),
	\end{equation}
	where
	\[
	c_V(\tau):=2M_{0,\Pi}(\tau)+3M_{1,\Pi}(\tau)+M_{2,\Pi}(\tau).
	\]
	In particular, if $\Dt f\in\mathrm{Lip}^{\oplus}_{L}(\alpha)$, that is,
	$\omega^{\oplus}(\Dt f,\eta)\le L\eta^{\alpha}$ for all $\eta>0$, then the
	left-hand side of \eqref{eq:voron} is $O(w^{-\alpha})$.
\end{theorem}

\begin{proof}
	Put $F=\Phi f$, $y=\tan x$ and $u=wy$, so that $F'=\Phi(\Dt f)$ is bounded and
	uniformly continuous on $\RR$, and $\omega(F',\cdot)=\omega^{\oplus}(\Dt f,\cdot)$.
	For $v,y\in\RR$,
	\[
	F(v)-F(y)-F'(y)(v-y)=\int_y^v\big(F'(s)-F'(y)\big)\,ds,
	\]
	whence, using \eqref{eq:omegaprop} with $\eta=1/w$,
	\[
	\big|F(v)-F(y)-F'(y)(v-y)\big|\le|v-y|\,\omega\big(F',|v-y|\big)
	\le\big(|v-y|+w|v-y|^{2}\big)\,\omega\Big(F',\frac1w\Big).
	\]
	Since $F$ is Lipschitz and $M_{1,\Pi}(\tau)\le M_{0,\Pi}(\tau)+M_{2,\Pi}(\tau)<\infty$,
	the series \eqref{eq:TK2} converges absolutely. Moreover
	$w\int_{k/w}^{(k+1)/w}(v-y)\,dv=(k-u+\frac12)/w$, so that (K2) and the constancy of
	the first moment give
	$\sum_k\chi(u-k)\,w\int_{k/w}^{(k+1)/w}(v-y)\,dv=(m_1+\frac12)/w$. Hence, by
	\eqref{eq:transfid},
	\[
	w\big[\TwK f(x)-f(x)\big]-\Big(m_1+\frac12\Big)F'(y)
	=w\sum_{k\in\ZZ}\chi(u-k)\,w\int_{k/w}^{(k+1)/w}
	\big[F(v)-F(y)-F'(y)(v-y)\big]\,dv .
	\]
	For $v\in[k/w,(k+1)/w]$ one has $w|v-y|\le|k-u|+1$, hence
	\[
	w\cdot w\int_{k/w}^{(k+1)/w}\big(|v-y|+w|v-y|^{2}\big)\,dv
	\le(|k-u|+1)+(|k-u|+1)^{2}=|k-u|^{2}+3|k-u|+2 .
	\]
	Summing against $|\chi(u-k)|$ gives the bound
	$\big(M_{2,\Pi}(\tau)+3M_{1,\Pi}(\tau)+2M_{0,\Pi}(\tau)\big)\,\omega(F',1/w)$,
	uniformly in $x$; since $F'(y)=\Dt f(x)$, this is \eqref{eq:voron}.
\end{proof}

\begin{corollary}\label{cor:voron}
	Let the hypotheses of Theorem~\ref{thm:voron} hold with $m_1\neq-\frac12$. Then
	\[
	\lim_{w\to\infty}w\big(\TwK f(x)-f(x)\big)=\Big(m_1+\frac12\Big)\Dt f(x)
	\]
	uniformly in $x\in\J$. In particular, if $f$ is not constant, then
	$\|\TwK f-f\|_{\J}$ is exactly of order $w^{-1}$.
\end{corollary}

\begin{proof}
	Since $\Dt f\in\mathcal C(\J)$, we have $\omega^{\oplus}(\Dt f,1/w)\to0$ as
	$w\to\infty$. Hence, by \eqref{eq:voron},
	\[
	0\le\Big\|\,w\big(\TwK f-f\big)-\Big(m_1+\frac12\Big)\Dt f\,\Big\|_{\J}
	\le c_V(\tau)\,\omega^{\oplus}\Big(\Dt f,\frac1w\Big)\longrightarrow0
	\qquad(w\to\infty),
	\]
	so the norm in the middle tends to $0$. Since this norm is the supremum over
	$x\in\J$ of $\big|w\big(\TwK f(x)-f(x)\big)-(m_1+\frac12)\Dt f(x)\big|$, these
	differences tend to $0$ uniformly in $x$, which is the asserted limit. Finally,
	by the reverse triangle inequality,
	$w\|\TwK f-f\|_{\J}\to|m_1+\frac12|\,\|\Dt f\|_{\J}$. If $f$ is not constant, then
	$\Dt f=\cos^{2}x\,f'\not\equiv0$ on $\J$, and since $m_1\neq-\frac12$ this limit is
	positive; thus $\|\TwK f-f\|_{\J}$ is exactly of order $w^{-1}$.
\end{proof}
\section{Main results in $L^{p}_{\mu}$ spaces}\label{sec:Lp}
On a bounded interval with finite measure, uniform convergence trivially implies
$L^{p}$ convergence. Here
$\mu(\J)=\infty$, and that argument is unavailable: a sequence may converge uniformly
to $0$ on $\J$ without converging in $L^{p}_{\mu}(\J)$. We therefore prove the
corresponding step directly on $C_c(\J)$.

The following lemma plays the role of \cite[Theorem 4.2]{BVBS2007}.

\begin{lemma}\label{lem:cc}
Let $1\le p<\infty$ and $f\in C_c(\J)$. Then
\[
\lim_{w\to\infty}\big\|\TwK f-f\big\|_{p,\mu}=0 .
\]
\end{lemma}

\begin{proof}
Put $F=\Phi f\in C_c(\RR)$ and let $[-\eta,\eta]\supset\supp F$. By \eqref{eq:isom2}
and \eqref{eq:transfid},
$\|\TwK f-f\|^{p}_{p,\mu}=\int_{\RR}|S_w^{\chi}F-F|^{p}dy$. Fix $\varepsilon>0$ and
put $\gamma:=\eta+\Delta$ and fix $M>\gamma$, so that \eqref{eq:tail2} applies (note
$M>\eta$). First,
\[
\int_{|y|\le M}\big|S_w^{\chi}F-F\big|^{p}dy\ \le\ 2M\,
\big\|\TwK f-f\big\|^{p}_{\J}\ \longrightarrow\ 0\qquad(w\to\infty)
\]
by Theorem~\ref{thm:conv}. Second, for $|y|>M$ we have $F(y)=0$, while
$a_k^{w}(f)=0$ unless $[t_k/w,t_{k+1}/w]$ meets $[-\eta,\eta]$, which for $w\ge1$
forces $|t_k|\le\gamma w$. Hence, using $|a|^{p}\le\|a\|_{\infty}^{p-1}|a|$ together
with Theorem~\ref{thm:welldef},
\[
\int_{|y|>M}\big|S_w^{\chi}F\big|^{p}dy\ \le\
\big(M_{0,\Pi}(\tau)\|F\|_{\RR}\big)^{p-1}\|F\|_{\RR}
\sum_{|t_k|\le\gamma w}\int_{|y|>M}\big|\chi(wy-t_k)\big|\,dy .
\]
The number of indices with $|t_k|\le\gamma w$ is at most $2\gamma w/\delta+1$ and each
integral is smaller than $\varepsilon/w$ by \eqref{eq:tail2}; the right-hand side is
therefore $O(\varepsilon)$ uniformly in $w$. Letting $w\to\infty$ and then
$\varepsilon\to0$ completes the proof.
\end{proof}

The next estimate shows that $\TwK$ is well defined on $L^{p}_{\mu}(\J)$ and
bounded.

\begin{theorem}\label{thm:bdd}
Let $1\le p<\infty$ and let $\tau$ be a trigonometric kernel. Then for every
$f\in L^{p}_{\mu}(\J)$ and every $w>0$ one has $\TwK f\in L^{p}_{\mu}(\J)$ and
\begin{equation}\label{eq:bdd}
\big\|\TwK f\big\|_{p,\mu}\ \le\ C_{p}(\tau)\,\big\|f\big\|_{p,\mu},
\qquad
C_{p}(\tau):=M_{0,\Pi}(\tau)^{1-1/p}\;\|\tau\|_{1,\mu}^{1/p}\;\delta^{-1/p} .
\end{equation}
For a nonnegative kernel and the uniform partition $t_k=k$ one has
$C_{p}(\tau)=1$ for every $p$, so that $\TwK$ is a contraction on
$L^{p}_{\mu}(\J)$.
\end{theorem}

\begin{proof}
Write $m_0:=M_{0,\Pi}(\tau)$ and $\tau_k(x):=\chi(w\tan x-t_k)$. Since $\sum_k|\tau_k(x)|/m_0\le1$, Jensen's
inequality for the convex function $u\mapsto u^{p}$ gives
\[
\big|\TwK f(x)\big|^{p}\le\Big(\sum_{k}\big|a_k^{w}(|f|)\big|\,|\tau_k(x)|\Big)^{p}
\le m_0^{\,p-1}\sum_{k}\big|a_k^{w}(|f|)\big|^{p}\,|\tau_k(x)| .
\]
Applying Jensen's inequality a second time, now to the probability measure
$\mu/\mu(I_k^{w})$ on $I_k^{w}$ and using \eqref{eq:cells},
\[
\big|a_k^{w}(|f|)\big|^{p}\le\frac{1}{\mu(I_k^{w})}\int_{I_k^{w}}|f|^{p}d\mu
=\frac{w}{\Delta_k}\int_{I_k^{w}}|f|^{p}d\mu .
\]
Integrating over $\J$ and interchanging sum and integral,
\[
\big\|\TwK f\big\|^{p}_{p,\mu}\le M_0^{\,p-1}\sum_{k}\frac{w}{\Delta_k}
\Big(\int_{I_k^{w}}|f|^{p}d\mu\Big)\int_{\J}|\tau_k|\,d\mu .
\]
The last integral is computed by the substitutions $y=\tan x$ and $u=wy-t_k$:
\[
\int_{\J}\big|\chi(w\tan x-t_k)\big|\sec^{2}x\,dx=\int_{\RR}|\chi(wy-t_k)|\,dy
=\frac{\|\chi\|_{L^{1}(\RR)}}{w}=\frac{\|\tau\|_{1,\mu}}{w}.
\]
Since $\Delta_k\ge\delta$ and the cells $I_k^{w}$ tile $\J$, we obtain
\[
\big\|\TwK f\big\|^{p}_{p,\mu}\le M_0^{\,p-1}\,
\frac{\|\tau\|_{1,\mu}}{\delta}\int_{\J}|f|^{p}d\mu ,
\]
which is \eqref{eq:bdd}. Finally, if $\tau\ge0$ then (K2) gives
$M_{0,\Pi}(\tau)=1$ for every node sequence $\Pi$. If moreover $t_k=k$, then
$\delta=1$ and integrating (K2) over $u\in[0,1]$ yields
$\|\tau\|_{1,\mu}=\|\chi\|_{L^{1}(\RR)}=\int_0^1\sum_k\chi(u-k)\,du=1$; hence
$C_p(\tau)=1$. For irregular nodes $\|\chi\|_{L^{1}(\RR)}$ need not equal $1$ even
for nonnegative kernels (e.g.\ $t_k=2k$ and $\chi(y)=B_2(y/2)$ satisfy (K2) with
$\|\chi\|_{L^{1}(\RR)}=2$), which is why $\|\tau\|_{1,\mu}$ is kept explicit in
\eqref{eq:bdd}.
\end{proof}

Using the density of $C_c(\J)$ in $L^{p}_{\mu}(\J)$ we can now extend
Theorem~\ref{thm:conv} to arbitrary $L^{p}_{\mu}$ functions; this is the analogue on
$(\J,\mu)$ of \cite[Corollary 5.2]{BVBS2007}, and it is the main result of this
section.

\begin{theorem}\label{thm:Lpconv}
Let $1\le p<\infty$ and $f\in L^{p}_{\mu}(\J)$. Then
\[
\lim_{w\to\infty}\big\|\TwK f-f\big\|_{p,\mu}
=\lim_{w\to\infty}\Big(\int_{-\pi/2}^{\pi/2}\big|\TwK f(x)-f(x)\big|^{p}
\sec^{2}x\,dx\Big)^{1/p}=0 .
\]
\end{theorem}

\begin{proof}
Let $\varepsilon>0$. Since $C_c(\RR)$ is dense in $L^{p}(\RR)$ and
$\Phi(C_c(\J))=C_c(\RR)$, relation \eqref{eq:isom2} shows that $C_c(\J)$ is dense in
$L^{p}_{\mu}(\J)$; choose $g\in C_c(\J)$ with
\[
\|f-g\|_{p,\mu}<\frac{\varepsilon}{2}\Big(1+C_{p}(\tau)\Big)^{-1}.
\]
Then, by Theorem~\ref{thm:bdd} applied to $f-g$,
\[
\big\|\TwK f-f\big\|_{p,\mu}\le
\big\|\TwK f-\TwK g\big\|_{p,\mu}+\big\|\TwK g-g\big\|_{p,\mu}+\|g-f\|_{p,\mu}
\]
\[
\le\big(1+C_{p}(\tau)\big)\|f-g\|_{p,\mu}+\big\|\TwK g-g\big\|_{p,\mu} ,
\]
the first summand being $<\varepsilon/2$, while the second is $<\varepsilon/2$ for
all $w$ large by Lemma~\ref{lem:cc}. Since $\varepsilon$ was arbitrary, the proof is
complete.
\end{proof}

\section{Numerical examples}\label{sec:num}

Throughout this section we take the uniform partition $t_k=k$, so that
$\delta=\Delta=1$, and the kernel $\tau_{B_2}(v)=\big(1-|\tan v|\big)_+$, that is,
$\chi=B_2$. Since $B_2\ge 0$, one has $M_{0,\Pi}(\tau_{B_2})=\|\tau_{B_2}\|_{1,\mu}=1$
and $M_{1,\Pi}(\tau_{B_2})=1/2$; hence $c(\tau_{B_2})=5/2$ in
Theorem~\ref{thm:rate} and $C_p(\tau_{B_2})=1$ in Theorem~\ref{thm:bdd}.

\begin{example}\label{ex:smooth}
	Let
	\begin{equation}\label{eq:ex1}
		f_1(x)=\cos^{2}x\,\sin(4\tan x),\qquad x\in\J,
	\end{equation}
	so that, in the transferred variable $y=\tan x$,
	\[
	(\Phi f_1)(y)=\frac{\sin 4y}{1+y^{2}},\qquad y\in\RR .
	\]
\end{example}

\begin{figure}[!htbp]
	\centering
	\includegraphics[width=\textwidth]{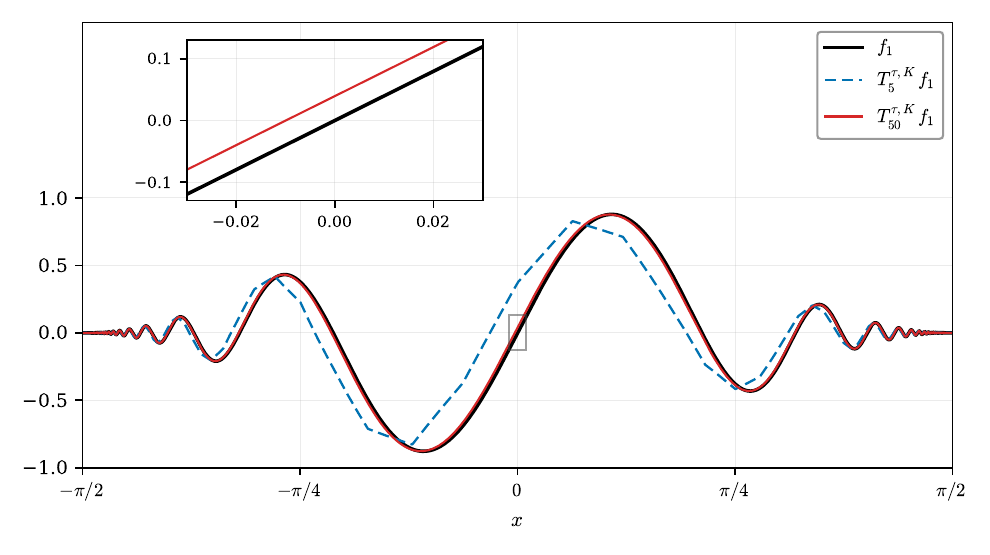}
	\caption{Example~\ref{ex:smooth}: $f_1$ (black), $T^{\tau,K}_{5}f_1$ (blue, dashed)
		and $T^{\tau,K}_{50}f_1$ (red), with kernel $\tau_{B_2}$ and $t_k=k$. The inset
		magnifies the boxed region around $x=0$: even for $w=50$ the approximation does
		not coincide with $f_1$.}
	\label{fig:ex1}
\end{figure}

\begin{example}\label{ex:jump}
	Let
	\begin{equation}\label{eq:ex2}
		f_2(x)=
		\begin{cases}
			\cos^{2}x\,\sin(4\tan x), & -\frac{\pi}{2}<x<-1,\\[3pt]
			e^{-|\tan x|}, & -1\le x<0.6,\\[3pt]
			-\frac{1}{2}, & 0.6\le x<1.1,\\[3pt]
			2\cos^{2}x, & 1.1\le x<\frac{\pi}{2},
		\end{cases}
	\end{equation}
	a piecewise-defined function with jump discontinuities at $x=-1$, $x=0.6$ and
	$x=1.1$. In the transferred variable $y=\tan x$,
	\[
	(\Phi f_2)(y)=
	\begin{cases}
		\dfrac{\sin 4y}{1+y^{2}}, & y<\tan(-1),\\[6pt]
		e^{-|y|}, & \tan(-1)\le y<\tan 0.6,\\[4pt]
		-\dfrac{1}{2}, & \tan 0.6\le y<\tan 1.1,\\[6pt]
		\dfrac{2}{1+y^{2}}, & y\ge\tan 1.1 .
	\end{cases}
	\]
\end{example}

\begin{figure}[!htbp]
	\centering
	\includegraphics[width=\textwidth]{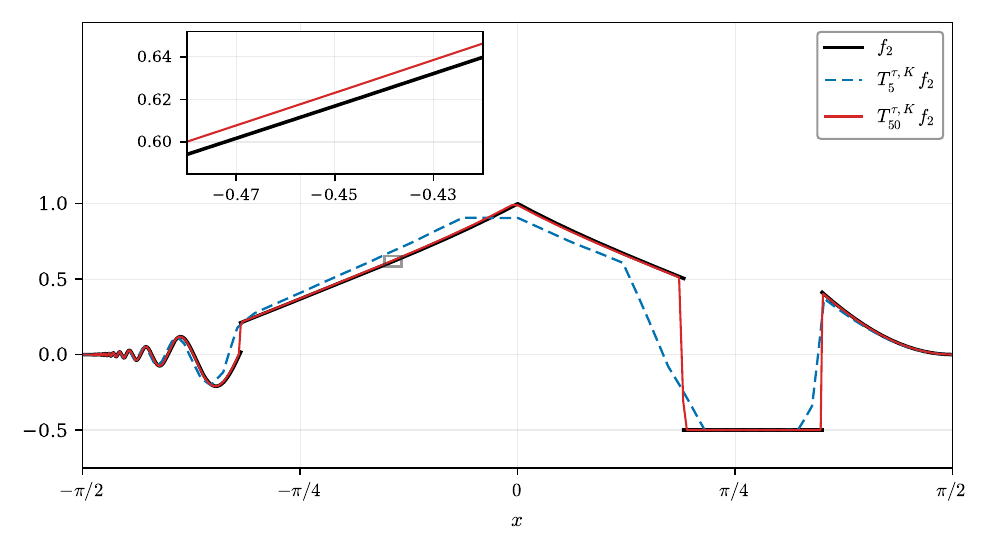}
	\caption{Example~\ref{ex:jump}: $f_2$ (black), $T^{\tau,K}_{5}f_2$ (blue, dashed)
		and $T^{\tau,K}_{50}f_2$ (red), with kernel $\tau_{B_2}$ and $t_k=k$. The inset
		magnifies the boxed region around the jump at $x=0.6$: $f_2$ jumps, whereas
		$T^{\tau,K}_{50}f_2$ makes a continuous transition without overshoot.}
	\label{fig:ex2}
\end{figure}

\FloatBarrier

To compare $\TwK$ with the classical operator, we extend $f$ by zero outside $\J$,
denote the extension by $\tilde f$, and apply to it the sampling Kantorovich
operator $S^{B_2}_w$ of \cite{BVBS2007} (that is, the operator in
\eqref{eq:transfid} with $\chi=B_2$ and $t_k=k$) directly in the variable $x$.
Both operators use the kernel $B_2$. They differ in the position of the nodes,
$k/w$ for $S^{B_2}_w$ and $\arctan(k/w)$ for $\TwK$, and in the measure used for
the cell means, $dx$ versus $d\mu$. Table~\ref{tab:point} reports the pointwise
errors at $x_0=1.3$, a point close to the endpoint $\pi/2$ at which both $f_1$ and
$f_2$ are continuous.

\begin{table}[!htbp]
	\centering
	\caption{Pointwise errors at $x_0=1.3$ of the classical sampling Kantorovich
		operator $S^{B_2}_w$, applied to the zero extension $\tilde f$, and of the
		trigonometric Kantorovich operator $T^{\tau_{B_2},K}_w$.}
	\label{tab:point}
	\begin{tabular}{rcc}
		\toprule
		$w$ & $\big|(S^{B_2}_w\tilde f_1)(1.3)-f_1(1.3)\big|$ & $\big|(T^{\tau_{B_2},K}_w f_1)(1.3)-f_1(1.3)\big|$\\
		\midrule
		3   & 0.065284 & 0.037228\\
		5   & 0.077503 & 0.016871\\
		10  & 0.068222 & 0.007221\\
		30  & 0.051607 & 0.002081\\
		50  & 0.027305 & 0.001206\\
		100 & 0.011075 & 0.000586\\
		300 & 0.002990 & 0.000190\\
		\bottomrule
	\end{tabular}
	
	\vspace{1.2em}
	
	\begin{tabular}{rcc}
		\toprule
		$w$ & $\big|(S^{B_2}_w\tilde f_2)(1.3)-f_2(1.3)\big|$ & $\big|(T^{\tau_{B_2},K}_w f_2)(1.3)-f_2(1.3)\big|$\\
		\midrule
		3   & 0.116963 & 0.010902\\
		5   & 0.060449 & 0.007014\\
		10  & 0.045677 & 0.003593\\
		30  & 0.016542 & 0.001218\\
		50  & 0.010080 & 0.000733\\
		100 & 0.005098 & 0.000367\\
		300 & 0.001712 & 0.000123\\
		\bottomrule
	\end{tabular}
\end{table}

For every $w$ the error of $\TwK$ is the smaller one. The reason is the clustering
of the nodes at the endpoints: at $x_0=1.3$ the cells of $\TwK$ have length about
$\cos^{2}(x_0)/w\approx 0.072/w$ in the variable $x$, against $1/w$ for
$S^{B_2}_w$. Accordingly, for $f_2$ the ratio of the two errors approaches
$\sec^{2}x_0\approx 13.97$. Near the centre of $\J$ the two operators behave
alike; for instance, at $x_0=0$ the errors for $f_1$ agree to three significant
digits for $w\ge 30$.
\section{Concluding remark}\label{sec:concl}

Nothing in Sections~\ref{sec:prelim}--\ref{sec:Lp} is specific to $\tan$. For a
$C^{1}$-diffeomorphism $\varphi\colon \J\to\RR$ with $\varphi'>0$ one sets
$x\oplus_\varphi s=\varphi^{-1}(\varphi(x)+s)$, $d\mu_\varphi=\varphi'dx$ and
\[
K^{\chi,\varphi}_{w}f(x)=\sum_{k\in\ZZ}\chi\big(w\varphi(x)-t_k\big)
\Big\{\frac{1}{\mu_\varphi(I_k^{w})}\int_{I_k^{w}}f\,d\mu_\varphi\Big\},\qquad
I_k^{w}=\big[\varphi^{-1}(t_k/w),\varphi^{-1}(t_{k+1}/w)\big],
\]
and Theorems~\ref{thm:welldef}--\ref{thm:Lpconv} hold verbatim, with
$\Dt$ replaced by $D_\varphi g=g'/\varphi'$ in Corollary~\ref{cor:lip}. 
The cases $\varphi = \text{id}$ and $\varphi = \log$ recover the classical \cite{BVBS2007} and the Mellin (exponential) Kantorovich
sampling operators (cf.~\cite{AAK2022,AK2023}). The choice $\varphi_1(x) = x/(1-\vert{}x\vert{})$ on $(-1,1)$ gives algebraic Kantorovich sampling operators. For these operators, $D_{\varphi_1}g(x) = (1-\vert{}x\vert{})^2 g'(x)$, and the smoothness required near the endpoints is relaxed even further than in Remark ~\ref{rem:weight}.

\end{document}